\documentclass[10pt,a4paper]{article}
\usepackage{amsmath,amssymb,amsthm}
\usepackage[margin=3cm]{geometry}
\usepackage[numbers,sort&compress]{natbib}
\usepackage{fancyhdr}
\usepackage{hyperref}
\theoremstyle{plain}
\newtheorem*{question}{Question}
\newtheorem{theorem}{Theorem}[section]

\newtheorem{lemma}{Lemma}[section]
\theoremstyle{definition}
\newtheorem{remark}{Remark}[section]
\newtheorem{example}{Example}
\numberwithin{equation}{section}

\allowdisplaybreaks[1]
\newcommand{\diff}{\frac{\mathrm d}{\mathrm dt}}
\newcommand{\ud}{\,\mathrm{d}}
\hypersetup{
  hidelinks,
  pdftitle={Critical threshold for wave breaking in the hyperelastic rod equation},
  pdfkeywords={Hyperelastic rod equation, wave breaking, conservation laws}
}

\begin{document}

\title{Critical threshold for wave breaking in the hyperelastic \\rod equation}
\author{
Jian Chen$^{1}$\thanks{chenj883@mail2.sysu.edu.cn (Jian Chen)},
\quad Zhaonan Luo$^{1}$\thanks{luozhn7@mail.sysu.edu.cn (Zhaonan Luo)},
\quad Yuchen Yang$^{1}$\thanks{yangych39@mail2.sysu.edu.cn (Yuchen Yang)},
\quad Zhaoyang Yin$^{1}$\thanks{mcsyzy@mail.sysu.edu.cn (Zhaoyang Yin)}
\\[2mm]
\small $^{1}$School of Science, Shenzhen Campus of Sun Yat-sen University,\\
\small Shenzhen 518107, China
}
\date{}
\maketitle

\begin{abstract}
\noindent
We consider the hyperelastic rod equation with initial data
$u_0\in H^s(\mathbb{R})$, $s>3/2$. For~$\gamma>1$, we prove that wave breaking occurs in finite time if and only if $u_0\not\equiv0$. In particular, this confirms a conjecture of Brandolese \cite{r3} on local-in-space blow-up criteria for $\gamma>4$. The restriction $\gamma>1$ is sharp, since for every
$\gamma\leq1$ the equation admits nontrivial global smooth solutions. Our proof relies on two local conservation laws and a convolution estimate.

\end{abstract}
\noindent\rule{\textwidth}{0.5pt}

\section{Introduction}\label{sec:introduction}
The transverse dimensions of a rod give rise to the dispersion of wave pulses~\cite{r1}. In a prestressed cylindrical rod, nonlinear axisymmetric waves
of finite length and amplitude can be described by the far-field
equation
\begin{align}\label{eq1}
  v_\tau+\sigma_1 vv_\xi+\sigma_2 v_{\tau\xi\xi}
  +\sigma_3(2v_\xi v_{\xi\xi}+v v_{\xi\xi\xi})=0,
\end{align}
which was derived by Dai \cite{r15} for a compressible
Mooney-Rivlin material.
Here $v(\tau,\xi)$ denotes the radial stretch relative to a
prestressed state. The coefficients $\sigma_1\ne0$, $\sigma_2<0$
and $\sigma_3\le0$ depend on the prestress and the material
constants of the rod. With the scaling
\begin{align*}
  \tau=\frac{3\sqrt{-\sigma_2}}{\sigma_1}\,t,\qquad
  \xi=\sqrt{-\sigma_2}\,x,\qquad
  u(t,x)=v(\tau,\xi)
\end{align*}
and $\gamma=\frac{3\sigma_3}{\sigma_1\sigma_2}$, Eq.~\eqref{eq1}
reduces to the following hyperelastic rod equation
\begin{align}\label{eq2}
  u_t-u_{txx}+3uu_x=\gamma(2u_xu_{xx}+uu_{xxx}),
  \qquad t>0,\quad x\in\mathbb{R}.
\end{align}
For certain compressible materials, Dai and Huo~\cite{r16} obtained values of $\gamma$ ranging from $-29.4760$ to $3.4174$. In what follows, we shall regard $\gamma$ as an arbitrary real parameter from both mathematical and physical perspectives. Constantin and Strauss~\cite{r13} first established local well-posedness for Eq.~\eqref{eq2} and proved the orbital stability of solitary waves for $\gamma\leq 1$. In recent years, the literature on the hyperelastic rod equation and its generalizations also covers the classification of traveling waves~\cite{r24}, nonuniform dependence on the initial data~\cite{r22}, and the existence of global weak solutions~\cite{r9,r21,r29,r33}.
In particular, various wave-breaking criteria have been established in~\cite{r3,r4,r25,r30,r31,r32}.

When $\gamma=1$, Eq.~\eqref{eq2} reduces to the celebrated Camassa-Holm (CH) equation
\begin{align}\label{eq3}
  u_t-u_{txx}+3uu_x=2u_xu_{xx}+uu_{xxx},
\end{align}
which appeared implicitly in the work of Fuchssteiner and
Fokas~\cite{r18} and was later derived by
Camassa and Holm~\cite{r8} as a model for the
unidirectional propagation of shallow water waves over a flat bottom. The CH equation is completely integrable and can be interpreted as the geodesic equation for the right-invariant $H^1$ metric on the diffeomorphism group
of the real line~\cite{r23,r10}.
It is worthwhile to mention that the CH equation is well known
for its peaked solitons (peakons), whose orbital stability in $H^1(\mathbb{R})$ was established by Constantin and Strauss~\cite{r14}. Over the past three decades, various aspects of the Cauchy problem
for Eq.~\eqref{eq3} have been extensively studied, including but
not limited to local well-posedness~\cite{r26,r17},
ill-posedness~\cite{r19}, wave breaking~\cite{r11,r12,r2,r20}, global conservative solutions~\cite{r6}, and global dissipative solutions~\cite{r7}.

Wave breaking occurs when the wave profile remains bounded while its slope becomes unbounded from below in finite time~\cite{r12,r10}. For the CH equation, Constantin and Escher~\cite{r12} proved that the solution
with initial data $u_0\in H^3(\mathbb{R})$ blows up in finite time if
\begin{align*}
  u_0'(x_0)<-\frac{1}{\sqrt{2}}\,\|u_0\|_{H^1}
  \qquad\text{for some } x_0\in\mathbb{R}.
\end{align*}
Let $m=u-u_{xx}$ denote the momentum and $m_0$ its initial value.
McKean~\cite{r27} later obtained a necessary and sufficient
condition for wave breaking in terms of $m_0$.
More precisely, for $u_0\in H^3(\mathbb{R})$ with
$m_0\in L^1(\mathbb{R})$, wave breaking occurs if and only if
\begin{align*}
  m_0(x_1)>0>m_0(x_2)
  \qquad\text{for some } x_1<x_2.
\end{align*}
The key ingredient in McKean's proof is that $m$ retains its sign
along characteristics.

However, for smooth solutions of the hyperelastic rod equation~\eqref{eq2}, the momentum satisfies
\begin{align*}
  m_t+\gamma u m_x+2\gamma u_x m=3(\gamma-1)uu_x,
\end{align*}
so that the sign of $m$ is no longer preserved in general
when $\gamma\ne1$. It is also convenient to rewrite Eq.~\eqref{eq2}
in the following nonlocal form
\begin{align}\label{eq4}
  u_t+\gamma uu_x+\partial_x p*
  \left(\frac{3-\gamma}{2}u^2+\frac{\gamma}{2}u_x^2\right)=0,
\end{align}
where $p(x)=\frac{1}{2}\mathrm e^{-|x|}$ is the fundamental solution of $1-\partial_x^2$ and $*$ denotes convolution on $\mathbb{R}$. Constantin and Strauss~\cite{r13} showed that, for $\gamma>0$, blow-up can occur only through wave breaking. For $1\leq\gamma\leq4$, Brandolese~\cite{r3} subsequently established a local-in-space blow-up criterion involving only the values of $u_0$ and $u_0'$ at a single point. More precisely, he proved that the solution of Eq.~\eqref{eq2} with initial data $u_0\in H^s(\mathbb{R})$, $s>3/2$, blows up in finite time if there exists $x_0\in\mathbb{R}$ such that
\begin{align}\label{eq5}
  u_0'(x_0)<-\beta_\gamma |u_0(x_0)|,
  \qquad
  \beta_\gamma=\left|\sqrt{\frac{3}{\gamma}-\frac{3}{4}}
  -\frac{1}{2}\right|.
\end{align}
Brandolese and Cortez~\cite{r5} further deduced from \eqref{eq5} that every nonzero
initial datum satisfying
\begin{align}\label{eq6}
  u_0(x)=o\bigl(\mathrm e^{-\beta_\gamma|x|}\bigr)
  \qquad\text{as } |x|\to\infty
\end{align}
leads to wave breaking.
In particular, since $\beta_3=0$ and $u_0$ vanishes as
$|x|\to\infty$, we recover the following result.

\begin{theorem}[{Constantin and Strauss~\cite{r13}}]\label{th1}
If $\gamma=3$, then all solutions of Eq.~\eqref{eq2} with
initial data $u_0\in H^3(\mathbb{R})$, $u_0\not\equiv0$, blow up in
finite time.
\end{theorem}
For $1<\gamma\leq4$ with $\gamma\ne3$, however,
$\beta_\gamma>0$, so that the decay condition
\eqref{eq6} is no longer automatically satisfied.
In fact, for each such $\gamma$, there exist smooth, strictly
positive initial data satisfying neither
\eqref{eq5} nor \eqref{eq6}
(see Example~\ref{ex:algebraic}). The proof of \eqref{eq5} relies on the following pointwise convolution estimate~\cite{r3}. For $0\leq\gamma\leq4$ and $0\leq\beta\leq1$,
\begin{align}\label{eq7}
  (p\pm\beta p_x)*
  \left(\frac{3-\gamma}{2}u^2+\frac{\gamma}{2}u_x^2\right)
  \geq\delta_\gamma u^2,
\end{align}
where
\begin{align*}
  \delta_\gamma=\frac{\sqrt{\gamma}}{4}
  \left(\sqrt{12-3\gamma}-\sqrt{\gamma}\right).
\end{align*}
For $\gamma>4$, no estimate of the form \eqref{eq7} holds~\cite{r5}. Nevertheless, Brandolese~\cite[Remark~4.1]{r3} conjectured that the local criterion \eqref{eq5} remains valid for $\gamma>4$ with a suitable constant in place of $\beta_\gamma$. This conjecture, together with the result for $\gamma=3$, suggests the following question.

\begin{question}
\emph{Does the theorem of Constantin and Strauss extend to
all $\gamma>1$?}
\end{question}

Our main result provides an affirmative answer to this question.
\begin{theorem}\label{th2}
Let $\gamma>1$ and $u_0\in H^s(\mathbb{R})$ with $s>3/2$, and $T>0$ be the maximal existence time of
the solution $u$ to Eq.~\eqref{eq4} with initial
data $u_0$. Then
\begin{align*}
  T<\infty \quad\Longleftrightarrow\quad u_0\not\equiv0.
\end{align*}
Moreover, if $T<\infty$, then
\begin{align*}
  \sup_{0\leq t<T}\|u(t)\|_{L^\infty}<\infty,
  \qquad
  \liminf_{t\uparrow T}\inf_{x\in\mathbb{R}}u_x(t,x)=-\infty.
\end{align*}
\end{theorem}
\begin{remark}\label{rem:endpoint}
(1).~Theorem~\ref{th2} strictly improves Brandolese's
criterion~\eqref{eq5} for $1<\gamma\leq4$,
$\gamma\ne3$, and confirms his conjecture for $\gamma>4$.
In both cases, the coefficient of $|u_0(x_0)|$ can be taken
to be zero.\par
\noindent (2).~The restriction $\gamma>1$ in Theorem~\ref{th2} is sharp.
Indeed, for $\gamma<1$, Eq.~\eqref{eq2} admits smooth
solitary waves~\cite{r13}.
For $\gamma=1$, let $m_0$ be a nonnegative and nonzero
function in $C_c^\infty(\mathbb{R})$. Then the initial datum $u_0=p*m_0$ gives rise to a global smooth solution~\cite{r11,r28}.
\end{remark}

\begin{example}\label{ex:algebraic}
Let $1<\gamma\leq4$, $\gamma\ne3$, and set
\begin{align*}
  u_0(x)=\frac{1}{\sqrt{1+4\beta_\gamma^2x^2}}.
\end{align*}
Then $u_0\in H^s(\mathbb{R})$ for every $s\geq0$ and
\begin{align*}
  \frac{|u_0'(x)|}{u_0(x)}
  =\frac{4\beta_\gamma^2|x|}{1+4\beta_\gamma^2x^2}\leq\beta_\gamma,
  \qquad
  u_0(x)\sim\frac{1}{2\beta_\gamma|x|}
  \quad\text{as } |x|\to\infty.
\end{align*}
Thus neither \eqref{eq5} nor \eqref{eq6} holds,
yet the solution breaks in finite time by Theorem~\ref{th2}.
\end{example}

The main idea in our proof of Theorem~\ref{th2} is to replace the pointwise bound \eqref{eq7} by an integral estimate which remains valid for $\gamma>4$. More precisely, for every $\gamma\geq1$ we have
\begin{align*}
  \int_{\mathbb{R}} (2u^2+u_x^2)
  \Bigl[\gamma u^2+p*\bigl((3-\gamma)u^2+\gamma u_x^2\bigr)\Bigr]\ud x
  \geq \int_{\mathbb{R}} \bigl(5u^4+(\gamma+2)u^2u_x^2\bigr)\ud x.
\end{align*}
The weight $2u^2+u_x^2$ arises when we combine the local conservation laws for $u$ and $u^2+u_x^2$ with the evolution equation for $\int_{\mathbb{R}} u_x^3\ud x$.
For $\gamma>1$, the resulting quartic terms control $\|u^2+u_x^2\|_{L^2}^2$, which allows us to rule out the existence of nontrivial global strong solutions.

The remainder of the paper is organized as follows. In Section~\ref{sec:preliminaries}, we recall the local well-posedness result and derive two local conservation laws. In Section~\ref{sec:proof}, we present the proof of Theorem~\ref{th2} by establishing several lemmas.

\section{Preliminaries}\label{sec:preliminaries}
We recall the local well-posedness and the precise
blow-up scenario for Eq.~\eqref{eq4}.

\begin{lemma}[{\cite{r13}}]\label{le1}
Let $u_0\in H^s(\mathbb{R})$ with $s>3/2$.
Then there exist a maximal existence time $T\in(0,\infty]$
and a unique strong solution $u$ to Eq.~\eqref{eq4}
with initial data $u_0$ such that
\begin{align*}
  u\in C([0,T);H^s(\mathbb{R}))\cap C^1([0,T);H^{s-1}(\mathbb{R})).
\end{align*}
The solution depends continuously on the initial data.
Moreover, the energy
\begin{align}\label{eq8}
  E(u)=\int_{\mathbb{R}} (u^2+u_x^2)\ud x
\end{align}
is conserved along solutions. If $\gamma>0$ and $T<\infty$, then
\begin{align}\label{eq9}
  \liminf_{t\uparrow T}\inf_{x\in\mathbb{R}}u_x(t,x)=-\infty.
\end{align}
\end{lemma}

By \eqref{eq8} and the Sobolev inequality, we have
\begin{align}\label{eq10}
  \|u(t)\|_{L^\infty}^2
  \leq\frac{1}{2}\|u_0\|_{H^1}^2,
  \qquad 0\leq t<T.
\end{align}

Since $p_x\in L^1(\mathbb{R})$, it follows from \eqref{eq4}
and Young's inequality that $u_t\in C([0,T);L^1(\mathbb{R}))$.
Hence $u_0-u(t)\in L^1(\mathbb{R})$ for all $t\in[0,T)$.
Let us define
\begin{align}
  F(t,x)&=\int_{-\infty}^x
  \bigl(u_0^2(y)+(u_0'(y))^2-u^2(t,y)-u_x^2(t,y)\bigr)\ud y,
  \label{eq11}\\
  G(t,x)&=\int_{-\infty}^x
  \bigl(u_0(y)-u(t,y)\bigr)\ud y.
  \label{eq12}
\end{align}

\begin{lemma}\label{le2}
Let $u$ be the solution given by Lemma~\ref{le1}. Then
\begin{align*}
  F,G\in C\bigl([0,T);H^1(\mathbb{R})\bigr)\cap C^1\bigl([0,T);L^2(\mathbb{R})\bigr)
\end{align*}
and, for $0\leq t<T$,
\begin{align}\label{eq13}
  G_t=\frac{\gamma}{2}u^2+
      p*\left(\frac{3-\gamma}{2}u^2+\frac{\gamma}{2}u_x^2\right),
  \qquad F_t=u(2G_t-u^2+\gamma u_x^2).
\end{align}
\end{lemma}

\begin{proof}
By Lemma~\ref{le1} and a density argument, we may assume $s\geq3$.
The formula for $G_t$ follows from \eqref{eq4} and
\eqref{eq12}. Differentiating \eqref{eq4}
with respect to $x$ and using $p_{xx}=p-\delta_0$, we find
\begin{align}\label{eq14}
  u_{tx}+\gamma uu_{xx}=\frac{3}{2}u^2-\frac{\gamma}{2}u_x^2-G_t.
\end{align}
Multiplying $u_t=-\partial_x G_t$ by $2u$ and \eqref{eq14} by $2u_x$,
we obtain
\begin{align*}
  \partial_t(u^2)+2\partial_x(uG_t)
    &=2u_xG_t,\\
  \partial_t(u_x^2)+\partial_x(\gamma uu_x^2-u^3)
    &=-2u_xG_t.
\end{align*}
Adding these two identities yields the local conservation law
\begin{align}\label{eq15}
  \partial_t(u^2+u_x^2)+\partial_x\bigl[u(2G_t-u^2+\gamma u_x^2)\bigr]=0.
\end{align}
Integration of \eqref{eq15} from $-\infty$ to $x$
gives the formula for $F_t$. Since $F(0)=G(0)=0$, the asserted regularity follows from \eqref{eq11}-\eqref{eq13}.
\end{proof}

\section{Wave breaking}\label{sec:proof}
We first prove the integral estimate stated in the introduction.
\begin{lemma}\label{le3}
Let $\gamma\geq1$. Then for all $t\in[0,T)$ we have
\begin{align}\label{eq16}
  2\int_{\mathbb{R}}(2u^2+u_x^2)G_t\ud x
  \geq\int_{\mathbb{R}}\bigl(5u^4+(\gamma+2)u^2u_x^2\bigr)\ud x.
\end{align}
\end{lemma}

\begin{proof}
In view of \eqref{eq13}, we may write
\begin{align}\label{eq17}
  2G_t=u^2+p*(2u^2+u_x^2)
       +(\gamma-1)\bigl[u^2+p*(u_x^2-u^2)\bigr].
\end{align}
Taking $\gamma=\beta=1$ in \eqref{eq7}, we obtain
\begin{align}\label{eq18}
  p*(2u^2+u_x^2)-u^2\geq\bigl|p_x*(2u^2+u_x^2)\bigr|.
\end{align}
Since $(1-\partial_x^2)p=\delta_0$, integration by parts yields
\begin{align}\label{eq19}
  \int_{\mathbb{R}}(2u^2+u_x^2)\bigl[u^2+p*(2u^2+u_x^2)\bigr]\ud x&=2\int_{\mathbb{R}} u^2(2u^2+u_x^2)\ud x
        +\int_{\mathbb{R}}(u^2+u_x^2)\bigl[p*(2u^2+u_x^2)\bigr]\ud x\nonumber\\
  &\qquad\quad-2\int_{\mathbb{R}} uu_x\bigl[p_x*(2u^2+u_x^2)\bigr]\ud x\nonumber\\
  &\quad\geq 2\int_{\mathbb{R}} u^2(2u^2+u_x^2)\ud x+\int_{\mathbb{R}} u^2(u^2+u_x^2)\ud x\nonumber\\
  &\quad=\int_{\mathbb{R}}(5u^4+3u^2u_x^2)\ud x,
\end{align}
where we used \eqref{eq18} and $2|uu_x|\leq u^2+u_x^2$.

On the other hand, Young's inequality and $\|p\|_{L^1}=1$ give
\begin{align*}
  \int_{\mathbb{R}} u^2(u^2-p*u^2)\ud x
  \geq\|u^2\|_{L^2}^2-\|u^2\|_{L^2}\|p*u^2\|_{L^2}
  \geq0.
\end{align*}
Since $p$ is even and nonnegative, it follows that
\begin{align}\label{eq20}
  &\int_{\mathbb{R}}(2u^2+u_x^2)\bigl[u^2+p*(u_x^2-u^2)\bigr]\ud x\nonumber\\
  &\quad=\int_{\mathbb{R}} u^2u_x^2\ud x
        +2\int_{\mathbb{R}} u^2(u^2-p*u^2)\ud x
        +\int_{\mathbb{R}} u_x^2\bigl[p*(u^2+u_x^2)\bigr]\ud x\nonumber\\
  &\quad\geq\int_{\mathbb{R}} u^2u_x^2\ud x.
\end{align}
Combining \eqref{eq19} and \eqref{eq20}
with \eqref{eq17}, we obtain \eqref{eq16}.
\end{proof}

We next use \eqref{eq16} to derive the following key
differential inequality.

\begin{lemma}\label{le4}
Let $\gamma>1$. Then for all $t\in[0,T)$ we have
\begin{align}\label{eq21}
  \diff\int_{\mathbb{R}}\left(u_0F-(u^2+u_x^2)G-\frac{1}{2}u_x^3\right)\ud x
  \geq\frac{\min\{1,\gamma-1\}}{4}\|u^2+u_x^2\|_{L^2}^2.
\end{align}
\end{lemma}

\begin{proof}
By Lemma~\ref{le1} and a density argument, it suffices to prove
\eqref{eq21} for $s\geq3$.
Testing \eqref{eq15} against $G$ and integrating by parts,
we find
\begin{align}
  \diff\int_{\mathbb{R}}\bigl(u_0F-(u^2+u_x^2)G\bigr)\ud x
  &=\int_{\mathbb{R}}\bigl((u_0-G_x)F_t-(u^2+u_x^2)G_t\bigr)\ud x\notag\\
  &=\int_{\mathbb{R}}\bigl(\gamma u^2u_x^2-u^4+(u^2-u_x^2)G_t\bigr)\ud x,
  \label{eq22}
\end{align}
where we used \eqref{eq13} and $G_x=u_0-u$.

In view of \eqref{eq16}, we write
\begin{align*}
u^2-u_x^2=\frac{1}{2}(2u^2+u_x^2)-\frac{3}{2}u_x^2.
\end{align*}
To deal with the term involving $u_x^2G_t$, we multiply
\eqref{eq14} by $3u_x^2$ and integrate by parts. This gives
\begin{align}\label{eq23}
  \diff\int_{\mathbb{R}} u_x^3\ud x
  =\frac{9}{2}\int_{\mathbb{R}} u^2u_x^2\ud x
   -\frac{\gamma}{2}\int_{\mathbb{R}} u_x^4\ud x
   -3\int_{\mathbb{R}} u_x^2G_t\ud x.
\end{align}
Subtracting one half of \eqref{eq23} from \eqref{eq22}
and using \eqref{eq16}, we obtain
\begin{align}
  &4\diff\int_{\mathbb{R}}\left(u_0F-(u^2+u_x^2)G-\frac{1}{2}u_x^3\right)\ud x\notag\\
  &\quad=\int_{\mathbb{R}}\bigl(-4u^4+(4\gamma-9)u^2u_x^2+\gamma u_x^4\bigr)\ud x
        +2\int_{\mathbb{R}}(2u^2+u_x^2)G_t\ud x\notag\\
  &\quad\geq\int_{\mathbb{R}}(u^2-u_x^2)^2\ud x
        +(\gamma-1)\int_{\mathbb{R}}(5u^2u_x^2+u_x^4)\ud x\notag\\
  &\quad=\int_{\mathbb{R}}\bigl[(u^2-u_x^2)^2+4(\gamma-1)u^2u_x^2\bigr]\ud x
        +(\gamma-1)\int_{\mathbb{R}} u_x^2(u^2+u_x^2)\ud x\notag\\
  &\quad\geq\min\{1,\gamma-1\}\int_{\mathbb{R}}(u^2+u_x^2)^2\ud x,
  \label{eq24}
\end{align}
where we used $(u^2+u_x^2)^2=(u^2-u_x^2)^2+4u^2u_x^2$.
\end{proof}


To estimate the integral in \eqref{eq21} from above,
we shall use the following two lemmas.

\begin{lemma}\label{le5}
Let $\gamma>1$. Then for all $(t,x)\in[0,T)\times\mathbb{R}$ we have
\begin{align}\label{eq25}
  |F(t,x)|\leq\|u_0\|_{H^1}^2,\qquad
  G(t,x)\geq-\frac{\sqrt{2}(\gamma-1)}{\sqrt{\gamma}}\|u_0\|_{H^1}.
\end{align}
\end{lemma}

\begin{proof}
The first inequality follows at once from \eqref{eq8}
and \eqref{eq11}. By \eqref{eq13}, we have
\begin{align*}
  2(1-\partial_x^2)G_t-(1-\gamma\partial_x^2)u^2
  =2u^2+\gamma u_x^2\geq0.
\end{align*}
Since $G(0)=0$ and $G_x=u_0-u$, integration from $0$ to $t$ gives
\begin{align*}
  (1-\gamma\partial_x^2)
  \left(G(t)-\frac{1}{2}\int_0^t u^2(\tau)\ud\tau\right)
  &\geq-(\gamma-1)G_{xx}(t)\\
  &=(\gamma-1)\partial_x\bigl(u(t)-u_0\bigr).
\end{align*}
Convolving with the positive fundamental solution
$\frac{1}{\sqrt{\gamma}}p\left(\frac{x}{\sqrt{\gamma}}\right)$
of $1-\gamma\partial_x^2$, we obtain
\begin{align*}
  G(t,x)
  &\geq\frac{1}{2}\int_0^t u^2(\tau,x)\ud\tau
       +\frac{\gamma-1}{\gamma}
        \int_{\mathbb{R}} p_x\left(\frac{x-y}{\sqrt{\gamma}}\right)
        \bigl(u(t,y)-u_0(y)\bigr)\ud y\\
  &\geq-\frac{\gamma-1}{\sqrt{\gamma}}\|u(t)-u_0\|_{L^\infty}\\
  &\geq-\frac{\sqrt{2}(\gamma-1)}{\sqrt{\gamma}}\|u_0\|_{H^1},
\end{align*}
where we used $\|p_x\|_{L^1}=1$ and \eqref{eq10}.
\end{proof}

Since $u_0$ need not belong to $L^1(\mathbb{R})$, we next derive an
$L^2$-estimate for $F$ to bound $\int_{\mathbb{R}} u_0F\ud x$.

\begin{lemma}\label{le6}
Let $\gamma>1$ and $u_0\not\equiv0$. Then there exist $c,C>0$
such that for all $t\in[0,T)$,
\begin{align}
  \bigl(1+\|F\|_{L^2}^2\bigr)^{\frac{1}{2}}\|u^2+u_x^2\|_{L^2}
  &\geq c,\label{eq26}\\
  \diff\bigl(1+\|F\|_{L^2}^2\bigr)^{\frac{1}{2}}
  &\leq C\|u^2+u_x^2\|_{L^2}^2.\label{eq27}
\end{align}
\end{lemma}

\begin{proof}
It follows from \eqref{eq8} and \eqref{eq11} that
\begin{align*}
  \int_{\mathbb{R}} |F|\bigl(u_0^2+(u_0')^2-u^2-u_x^2\bigr)\ud x
  =\int_{\mathbb{R}} |F|F_x\ud x
  =0.
\end{align*}
Integrating by parts and using $2|u_0u_0'|\leq u_0^2+(u_0')^2$, we obtain
\begin{align*}
  0<\int_{\mathbb{R}} u_0^2\bigl(u_0^2+(u_0')^2\bigr)\ud x
  &=\int_{\mathbb{R}} u_0^2(u^2+u_x^2)\ud x+\int_{\mathbb{R}} u_0^2F_x\ud x\\
  &=\int_{\mathbb{R}} u_0^2(u^2+u_x^2)\ud x-2\int_{\mathbb{R}} u_0u_0'F\ud x\\
  &\leq\int_{\mathbb{R}} u_0^2(u^2+u_x^2)\ud x
       +\int_{\mathbb{R}} |F|\bigl(u_0^2+(u_0')^2\bigr)\ud x\\
  &=\int_{\mathbb{R}} (u_0^2+|F|)(u^2+u_x^2)\ud x\\
  &\leq C\bigl(1+\|F\|_{L^2}^2\bigr)^{\frac{1}{2}}\|u^2+u_x^2\|_{L^2}.
\end{align*}
This proves \eqref{eq26}.

On the other hand, by \eqref{eq13} and Young's inequality we get
\begin{align*}
  \|2G_t-u^2+\gamma u_x^2\|_{L^2}\leq C\|u^2+u_x^2\|_{L^2}.
\end{align*}
The Cauchy-Schwarz inequality, together with \eqref{eq8}
and \eqref{eq25}, yields
\begin{align*}
  \frac{1}{2}\diff\|F\|_{L^2}^2
  &=\int_{\mathbb{R}} Fu(2G_t-u^2+\gamma u_x^2)\ud x\\
  &\leq\|F\|_{L^\infty}\|u\|_{L^2}\|2G_t-u^2+\gamma u_x^2\|_{L^2}\\
  &\leq C\|u^2+u_x^2\|_{L^2}.
\end{align*}
Combining this inequality with \eqref{eq26}, we deduce that
\begin{align*}
  \diff\bigl(1+\|F\|_{L^2}^2\bigr)^{\frac{1}{2}}
  &\leq\frac{C\|u^2+u_x^2\|_{L^2}}{\bigl(1+\|F\|_{L^2}^2\bigr)^{1/2}}\\
  &\leq C\|u^2+u_x^2\|_{L^2}^2.
\end{align*}
This completes the proof of Lemma~\ref{le6}.\qedhere
\end{proof}

\begin{proof}[\normalfont\bfseries Proof of Theorem~\ref{th2}]
If $u_0\equiv0$, then $T=\infty$ by uniqueness. Assume now that
$u_0\not\equiv0$. Since $F(0)=0$, Lemma~\ref{le6} yields
\begin{align}
  \frac{c}{\|u^2(t)+u_x^2(t)\|_{L^2}}
  &\leq\bigl(1+\|F(t)\|_{L^2}^2\bigr)^{\frac{1}{2}}\notag\\
  &\leq 1+C\int_0^t\|u^2(\tau)+u_x^2(\tau)\|_{L^2}^2\ud\tau.
  \label{eq28}
\end{align}
Choose $\varepsilon>0$ small such that $4C\varepsilon<\min\{1,\gamma-1\}$,
where $C$ is the constant in \eqref{eq28}.
Since $u_0\in L^2(\mathbb{R})$, there exists $R>0$ such that
\begin{align*}
  \int_{|x|>R}u_0^2\ud x<\varepsilon^2.
\end{align*}
It follows from \eqref{eq25}, \eqref{eq28} and the
Cauchy-Schwarz inequality that
\begin{align*}
  \left|\int_{\mathbb{R}} u_0F(t)\ud x\right|
  &\leq\|u_0\|_{H^1}^2\int_{-R}^R|u_0|\ud x
       +\varepsilon\|F(t)\|_{L^2}\\
  &\leq C_\varepsilon+C\varepsilon\int_0^t
       \|u^2(\tau)+u_x^2(\tau)\|_{L^2}^2\ud\tau.
\end{align*}
Integrating \eqref{eq21} from $0$ to $t$ and using this estimate
together with \eqref{eq8} and \eqref{eq25}, we obtain
\begin{align}
  &\frac{\min\{1,\gamma-1\}}{4}\int_0^t
    \|u^2(\tau)+u_x^2(\tau)\|_{L^2}^2\ud\tau\notag\\
  &\quad\leq\int_{\mathbb{R}}\left(u_0F-(u^2+u_x^2)G-\frac{1}{2}u_x^3\right)(t,x)\ud x
        +\frac{1}{2}\int_{\mathbb{R}}(u_0')^3\ud x\notag\\
  &\quad\leq C_\varepsilon+\frac{1}{2}\|u_0\|_{H^1}\|u_x^2(t)\|_{L^2}
        +C\varepsilon\int_0^t\|u^2(\tau)+u_x^2(\tau)\|_{L^2}^2\ud\tau.
  \label{eq29}
\end{align}
Recalling the choice of $\varepsilon$, we deduce from
\eqref{eq28} and \eqref{eq29} that
\begin{align*}
  \frac{c}{\|u^2(t)+u_x^2(t)\|_{L^2}}
  \leq 1+\int_0^t\|u^2(\tau)+u_x^2(\tau)\|_{L^2}^2\ud\tau
  \leq C\bigl(1+\|u^2(t)+u_x^2(t)\|_{L^2}\bigr).
\end{align*}
In particular,
\begin{align*}
  \|u^2(t)+u_x^2(t)\|_{L^2}
  \bigl(1+\|u^2(t)+u_x^2(t)\|_{L^2}\bigr)\geq c,
  \qquad 0\leq t<T.
\end{align*}
Hence $\underset{0\leq t<T}{\inf}\|u^2(t)+u_x^2(t)\|_{L^2}>0$, and
\begin{align*}
  1+\int_0^t\|u^2(\tau)+u_x^2(\tau)\|_{L^2}^2\ud\tau
  \leq C\|u^2(t)+u_x^2(t)\|_{L^2}.
\end{align*}
Consequently,
\begin{align*}
  \diff\left(1+\int_0^t
  \|u^2(\tau)+u_x^2(\tau)\|_{L^2}^2\ud\tau\right)^{-1}
  =-\frac{\|u^2(t)+u_x^2(t)\|_{L^2}^2}
         {\left(1+\displaystyle\int_0^t
         \|u^2(\tau)+u_x^2(\tau)\|_{L^2}^2\ud\tau\right)^2}
  \leq-c<0.
\end{align*}
Thus $T<\infty$. In view of \eqref{eq9} and
\eqref{eq10}, the proof is complete.
\end{proof}

\section*{Acknowledgment}
This work was supported by the National Natural Science Foundation of China (No. 12571261).

\end{document}